\documentclass[11pt,a4paper,reqno]{amsart}

\usepackage[T1]{fontenc}
\usepackage{lmodern}
\usepackage[utf8]{inputenc}
\usepackage{amsmath,amssymb,amsthm}
\usepackage{booktabs}
\usepackage{graphicx}
\usepackage{xcolor}
\usepackage{microtype}
\usepackage[margin=2.5cm]{geometry}
\usepackage[colorlinks=true,linkcolor=blue!60!black,citecolor=blue!60!black,urlcolor=blue!60!black]{hyperref}

\hypersetup{
  pdftitle={Hasse failures in square-class covers of the Bremner--Macleod cubic},
  pdfauthor={Xuankai Rong, Shuoxin Peng, and Panwang Wang}
}

\newtheorem{thm}{Theorem}[section]
\newtheorem{lem}[thm]{Lemma}
\newtheorem{cor}[thm]{Corollary}

\newcommand{\Q}{\mathbb{Q}}
\newcommand{\F}{\mathbb{F}}
\newcommand{\Z}{\mathbb{Z}}
\newcommand{\R}{\mathbb{R}}

\numberwithin{equation}{section}

\title[Hasse failures in square-class covers]{Hasse failures in square-class covers of the Bremner--Macleod cubic}

\author[X. Rong]{Xuankai Rong}
\address{School of Information Science and Technology, Shijiazhuang Tiedao University, Shijiazhuang 050043, China}
\email{rxuan894@gmail.com}

\author[S. Peng]{Shuoxin Peng}
\address{School of Artificial Intelligence and Data Science, Hebei University of Technology, Tianjin 300401, China}
\email{3553965083@qq.com}

\author[P. Wang]{Panwang Wang}
\address{Department of Mathematics and Physics, Shijiazhuang Tiedao University, Shijiazhuang 050043, China}
\email{wangpw@stdu.edu.cn}

\thanks{Corresponding author: Panwang Wang (\href{mailto:wangpw@stdu.edu.cn}{\texttt{wangpw@stdu.edu.cn}}).}


\begin{document}

\begin{abstract}
We determine local solubility and count Hasse-principle failures in the family
of smooth plane sextic square-class covers of the Bremner--Macleod cubic with
weights $(1,k,d)$. For every fixed positive integer $k$, we establish an
explicit positive relative natural density of prime parameters $d$ and an
Euler-product asymptotic for squarefree parameters. The logarithmic exponent
is $-1/4$ precisely when $k$ lies in the square class of $2$ or $6$, and is
$-3/8$ otherwise. Our proof combines a complete local criterion with a
genus-four quotient, on which Faltings' theorem renders global solubility
exceptional. A second, rank-zero elliptic quotient determines every rational
point for $k=2$ and all nonzero rational $d$, thereby making the otherwise
ineffective finite exception set completely explicit in weight two.
\end{abstract}

\maketitle

\section{Introduction}
Bremner and Macleod \cite{BM,corr} investigated the positive rational solutions
of the symmetric Diophantine equation
\begin{equation}\label{eq:cubic}
 \frac{a}{b+c}+\frac{b}{c+a}+\frac{c}{a+b}=4,
\end{equation}
which admits infinitely many solutions up to homogeneous scaling. Clearing
denominators in \eqref{eq:cubic} yields the smooth plane cubic $E:F(a,b,c)=0$,
where
\[
 F(a,b,c)=(a+b+c)^3-6(a+b+c)(ab+bc+ca)+7abc.
\]
Imposing prescribed square classes on the projective coordinates of $E$ leads
to the family of plane sextic covers
\[
 C_{k,d}:\quad F(x^2,ky^2,dz^2)=0\quad\text{in }\mathbb{P}^2,
\]
parameterised by rational numbers $k>0$ and $d\ne0$; for our counting problems
we restrict to positive integer parameters. For a fixed weight $k$, we ask
precisely when $C_{k,d}$ is everywhere locally soluble and how frequently local
solubility fails to imply the existence of a rational point. Although all
curves $C_{k,d}$ are geometrically isomorphic over $\overline{\Q}$, their
arithmetic local conditions give rise to two distinct logarithmic counting
exponents.

\begin{thm}\label{thm:universal}
Fix a positive integer $k$, and let $\kappa$ denote its squarefree part. Only
finitely many positive squarefree integers $d$ satisfy
$C_{k,d}(\Q)\ne\varnothing$. The primes $d$ for which $C_{k,d}$ violates the
Hasse principle have a positive relative natural density $\rho_k$, given
explicitly in Theorem~\ref{thm:prime-density}. Furthermore, if $N_k(X)$ counts
the odd positive squarefree integers $d\le X$ for which $C_{k,d}$ violates the
Hasse principle, then
\[
 N_k(X)\sim c_kX(\log X)^{\alpha_k-1},\qquad
 \alpha_k=\begin{cases}3/4,&\kappa\in\{2,6\},\\5/8,&\kappa\notin\{2,6\},\end{cases}
\]
with $c_k>0$ given by \eqref{eq:constant}. Counting all positive squarefree
parameters $d\le X$ multiplies the leading constant $c_k$ by $1$ if
$\kappa\equiv1\pmod4$, and by $3/2$ otherwise.
\end{thm}

The complete local solubility criterion is established in
Theorem~\ref{thm:local}; it treats primes dividing both weights as well as all
$2$-adic cases. A fixed genus-four intermediate quotient forces the globally
soluble parameters to form a finite set, so counting locally soluble curves
directly yields the Hasse-failure asymptotic. While this finite exception set
is in general ineffective, in weight two an additional elliptic quotient yields
a completely explicit global classification. Write $\Q^{\times2}$ for the group
of nonzero rational squares.

\begin{thm}\label{thm:global}
No nonzero coordinate product of a rational point on $F(a,b,c)=0$ belongs to
$2\Q^{\times2}$. Consequently, for every $d\in\Q^\times$,
\[
 C_{2,d}(\Q)=
 \begin{cases}
 \{(r:0:1),(-r:0:1)\},&d=-r^2,\\
 \{(0:r:1),(0:-r:1)\},&d=-2r^2,\\
 \varnothing,&d\notin-\Q^{\times2}\cup-2\Q^{\times2},
 \end{cases}\qquad r\in\Q^\times.
\]
\end{thm}

The elliptic curve model of \eqref{eq:cubic} is due to Bremner and Macleod
\cite{BM}. The numerator-weighted equations studied by Nguyen Duy Tan and
Nguyen Xuan Tho \cite{extension} vary that cubic model and exhibit a
Brauer--Manin obstruction to weak approximation; by contrast, here the base
cubic $E$ is fixed while its square-class covers vary. Clark's anti-Hasse
theorem \cite{clark} already yields positive-density families of prime twists,
and sextic counterexamples to the Hasse principle, including smooth plane
curves, appear in \cite{sextic,hirakawa}. Our main contributions are the
complete local characterisation of the family $C_{k,d}$
(Theorem~\ref{thm:local}), the exact prime densities and logarithmic-exponent
dichotomy (Theorems~\ref{thm:universal} and~\ref{thm:prime-density}), and the
effective global classification in weight two (Theorem~\ref{thm:global} and
Corollary~\ref{cor:effective}). The analytic input relies on standard
mean-value theory for multiplicative functions \cite{LSD}. Additional effective
weights and finite square-class sieves are documented in the accompanying
computational supplement.

\section{Global points via quotients}
None of the coordinate vertices lies on the cubic $E:F(a,b,c)=0$ arising from
\eqref{eq:cubic}, and the restriction to a coordinate line
\begin{equation}\label{eq:axis}
 F(a,b,0)=(a+b)(a^2-4ab+b^2)
\end{equation}
has three distinct roots. Hence each coordinate axis intersects $E$
transversely. Because the squaring map is \'etale away from the coordinate
axes and the intersections in \eqref{eq:axis} are transverse, every curve
$C_{k,d}$ is a smooth plane sextic of genus $10$. Sign changes on the
coordinates realise $C_{k,d}$ as a degree-four cover of $E$. Its quotient by
the involution $\sigma_z(x:y:z)=(x:y:-z)$ is the intermediate curve
\[
 D_k:\quad F(a,b,c)=0,\qquad w^2=kab\quad\text{in }\mathbb{P}^3.
\]
The rational function $a/b$ on $E$ has three simple zeros and three simple
poles, so the Riemann--Hurwitz formula gives $g(D_k)=4$. The quotient morphism
is $\pi_{k,d}(x:y:z)=(x^2:ky^2:dz^2:kxy)$. Setting $q_k(a:b:c:w)=(a:b:c)$, the
degree-four covering map to $E$ factors as $\nu_{k,d}=q_k\circ\pi_{k,d}$.

For positive $k$ and $d$, any rational point of $C_{k,d}$ lying on a coordinate
axis would force the ratio of the two remaining positive weighted coordinates
to equal $-1$ or $2\pm\sqrt{3}$ by \eqref{eq:axis}, which is impossible. Thus
$xyz\ne0$. The image of $(x:y:z)$ on $D_k$ uniquely determines the square class
of $d$, because
\begin{equation}\label{eq:twist-class}
 [d]=[kc/b].
\end{equation}
By Faltings' theorem \cite{faltings}, the genus-four curve $D_k$ has only
finitely many rational points. Consequently only finitely many positive
squarefree integers $d$ can satisfy $C_{k,d}(\Q)\ne\varnothing$, which proves
the finiteness assertion of Theorem~\ref{thm:universal}.

\begin{figure}[htbp]
\centering
\includegraphics[width=0.78\textwidth]{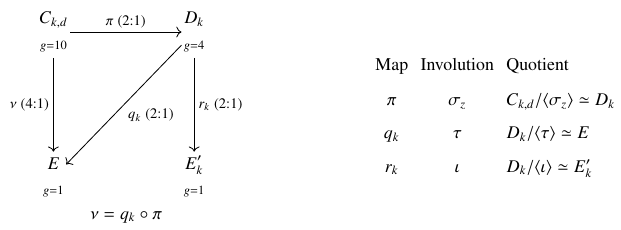}
\caption{Quotient morphisms over $\Q$, with $\pi=\pi_{k,d}$ and
$\nu=\nu_{k,d}$. The triangle commutes: $\nu=q_k\circ\pi$.
Arrow labels indicate the morphisms and their degrees, and $g$ denotes genus.}
\label{fig:quotients}
\end{figure}

The curve $D_k$ also admits a second elliptic quotient. Put $s=a+b$. The
identity
\begin{equation}\label{eq:symmetric}
 F(a,b,c)=(s+c)(s^2-4sc+c^2)+(c-6s)ab
\end{equation}
shows that the quotient of $D_k$ by the involution
$\iota(a:b:c:w)=(b:a:c:w)$ is given by
\[
 (6s-c)w^2=k(s+c)(s^2-4sc+c^2).
\]
Applying the projective linear transformation
\[
 (X:Y:Z)=(13k(s+c):91kw:6s-c)
\]
identifies this quotient cubic with the elliptic curve having affine model
\begin{equation}\label{eq:second-elliptic}
 E'_k:\quad Y^2=X(X^2-30kX+78k^2).
\end{equation}
Let $r_k:D_k\to E'_k$ denote the resulting degree-two quotient morphism. If
$k>0$ and $ab\ne0$, then $ab>0$ on $D_k(\Q)$, whence $s\ne0$; equation
\eqref{eq:symmetric} then rules out both $s+c=0$ and $6s-c=0$. Thus the image
under $r_k$ is an affine rational point of \eqref{eq:second-elliptic} with
$XY\ne0$. Writing $\tau(a:b:c:w)=(a:b:c:-w)$, Figure~\ref{fig:quotients}
summarises the quotient morphisms and their involutions.

\begin{lem}\label{lem:rank-zero}
For the elliptic curve $E'_2$ defined by \eqref{eq:second-elliptic}, we have
$E'_2(\Q)=\{O,(0,0)\}$.
\end{lem}

\begin{proof}
For an elliptic curve $E_{A,B}:Y^2=X(X^2+AX+B)$, descent via rational
$2$-isogeny \cite[Sections~3.5--3.6]{silverman-tate} uses the square-class
homomorphism $\alpha(O)=1$, $\alpha((0,0))=[B]$ and $\alpha((X,Y))=[X]$. Its
image is represented by signed squarefree divisors $b\mid B$, and each such $b$
lies in the image only if there exists a primitive integer solution to
\begin{equation}\label{eq:descent}
 N^2=bM^4+AM^2e^2+(B/b)e^4,\qquad\gcd(M,e)=1.
\end{equation}
For the $2$-isogenous curve $E_{\widehat{A},\widehat{B}}$ with $\widehat{A}=-2A$
and $\widehat{B}=A^2-4B$, the Mordell--Weil rank satisfies
\[
 2^{\operatorname{rank}E_{A,B}(\Q)}
       =|\alpha(E_{A,B}(\Q))|\,|\alpha(E_{\widehat{A},\widehat{B}}(\Q))|/4.
\]
For $E'_2$ in \eqref{eq:second-elliptic} we have $(A,B)=(-60,312)$ and
$(\widehat{A},\widehat{B})=(120,2352)$. On $E_{A,B}$, every negative divisor $b$
is excluded over $\R$, because the right-hand side of \eqref{eq:descent} is
strictly negative whenever $(M,e)\ne(0,0)$. The remaining non-trivial divisors
are ruled out by the following primitive congruence obstructions:
\begin{center}\small
\begin{tabular}{@{}lll@{}}
\toprule
$(A,B)$ & excluded squarefree $b$ & modulus\\\midrule
$(-60,312)$ & $2,3,26,39$ & $16$\\
$(-60,312)$ & $6,13$ & $7$\\
$(120,2352)$ & $\pm2,\pm6,\pm14,\pm42$ & $16$\\
$(120,2352)$ & $-1,-3,-7,-21$ & $9$\\
$(120,2352)$ & $7,21$ & $128$\\\bottomrule
\end{tabular}
\end{center}
In each row, substituting all pairs $(M,e)$ modulo the indicated prime power
with at least one coordinate a unit shows that the right-hand side of
\eqref{eq:descent} is never a square residue. For the final row, reduction
modulo $16$ first forces $M$ to be even and $e$ to be odd. Setting $M=2m$ and
$N=4n$ transforms \eqref{eq:descent} into
\[
 n^2=7m^4+30m^2e^2+21e^4\quad\text{or}\quad
 n^2=21m^4+30m^2e^2+7e^4.
\]
Modulo $8$, these right-hand sides are congruent to $5$ or $2$, and to $7$ or
$2$, respectively, depending on the parity of $m$; neither is a square modulo
$8$. Hence the two descent images are precisely $\{1,78\}$ and $\{1,3\}$,
generated by $O$ and $(0,0)$, so $\operatorname{rank}E'_2(\Q)=0$. Finally, at
the primes of good reduction $p=5$ and $p=11$, the reduced curves satisfy
$|E'_2(\F_5)|=2$ and $|E'_2(\F_{11})|=16$. Since prime-to-$p$ torsion injects
into $E'_2(\F_p)$, the torsion order divides $\gcd(2,16)=2$, completing the
proof.
\end{proof}

\begin{proof}[Proof of Theorem~\ref{thm:global}]
Suppose that a rational point $(a:b:c)$ on $F(a,b,c)=0$ satisfies
$ab=2q^2\ne0$ for some $q\in\Q^\times$. Choosing $w=2q$ gives a rational point
on $D_2$, whose image under $r_2:D_2\to E'_2$ in \eqref{eq:second-elliptic} is
an affine rational point of $E'_2(\Q)$ with $XY\ne0$, contradicting
Lemma~\ref{lem:rank-zero}. Permuting coordinates treats the products $bc$ and
$ca$ identically.

On $C_{2,d}$, this forces every rational point $(x:y:z)$ to satisfy $xy=0$. By
\eqref{eq:axis}, we then obtain $x^2+dz^2=0$ when $y=0$, or $2y^2+dz^2=0$ when
$x=0$, since the other two roots of \eqref{eq:axis} are irrational. Because the
coordinate vertices do not lie on $F=0$, the complete list of rational points
in Theorem~\ref{thm:global} follows immediately.
\end{proof}

\section{A complete local criterion}
For an odd prime $p$, let $\chi_p(u)=(u/p)$ denote the Legendre symbol. For a
$p$-adic unit $u$, define the condition
\begin{equation}\label{eq:B}
 B_p(u):\quad \chi_p(-u)=1\quad\text{or}\quad
             \bigl(p\ne3\ \text{and}\ \chi_p(2u)=\chi_p(3)=1\bigr).
\end{equation}
Quadratic reciprocity yields the equivalent formulation
\begin{equation}\label{eq:B-simple}
 B_p(u)\ \Longleftrightarrow\
 \begin{cases}
 \text{always},&p\equiv13,23\pmod{24},\\
 \chi_p(u)=\chi_p(-1),&\text{otherwise},
 \end{cases}
\end{equation}
where the second case includes $p=3$. Set $\mathcal{E}=\{3,11,19,31\}$.

\begin{thm}\label{thm:local}
Let $k$ and $d$ be positive squarefree integers. The curve $C_{k,d}$ always has
a real point. At an odd prime $p$, local solubility of $C_{k,d}(\Q_p)$ is
equivalent to the condition in the applicable row below:
\[
\begin{array}{c|l}
 p\nmid kd & p\notin\mathcal{E}\ \text{or}\ \chi_p(k)=-1\ \text{or}\ \chi_p(d)=-1\\
 p\mid d,\ p\nmid k & B_p(k)\\
 p\mid k,\ p\nmid d & B_p(d)\\
 p\mid k,\ p\mid d & B_p\bigl((d/p)/(k/p)\bigr).
\end{array}
\]
At $p=2$, local solubility of $C_{k,d}(\Q_2)$ is equivalent to
\[
\begin{array}{c|l}
 k,d\text{ odd}&\text{no condition}\\
 k\text{ even},\ d\text{ odd}&d\equiv3\pmod4\\
 k\text{ odd},\ d\text{ even}&k\equiv3\pmod4\\
 k=2u,\ d=2v\text{ even}&uv\equiv3\pmod4.
\end{array}
\]
For arbitrary positive integer weights, one first absorbs square factors into
the coordinates.
\end{thm}

\begin{lem}\label{lem:ramified}
Let $p$ be an odd prime. If exactly one of the three coefficient square classes
of $C_{k,d}$ has odd $p$-adic valuation, and the other two have unit ratio $u$,
then $C_{k,d}(\Q_p)\ne\varnothing$ if and only if $B_p(u)$ in \eqref{eq:B}
holds.
\end{lem}

\begin{proof}
Rescale the two unit weights to $1$ and $u$, and write the third weight as $p$
times a $p$-adic unit. In primitive $\Z_p$-coordinates, the two coordinates
carrying unit weights cannot both be divisible by $p$, since otherwise the cube
of the third weighted square would be the unique term of minimal valuation.
Reducing modulo $p$ via \eqref{eq:axis} therefore forces both unit-weight
coordinates to be units, with ratio $r$ satisfying
\[
 (r^2+u)(r^4-4ur^2+u^2)\equiv0\pmod p.
\]
For $p>3$, the second factor is equivalent to $(r-u/r)^2\equiv2u\pmod p$ and
$(r+u/r)^2\equiv6u\pmod p$, so $\chi_p(2u)=\chi_p(3)=1$. Conversely, when this
holds we may take $r=(\sqrt{6u}+\sqrt{2u})/2\in\Q_p$, while under
$\chi_p(-u)=1$ we take $r=\sqrt{-u}\in\Q_p$; in either case \eqref{eq:axis}
produces an exact axis point in $C_{k,d}(\Q_p)$. At $p=3$, we have
$F(a,b,0)\equiv(a+b)^3\pmod3$ by \eqref{eq:axis}, and the same reasoning yields
precisely $\chi_3(-u)=1$, which is again sufficient via the axis point
$(\sqrt{-u}:1:0)$.
\end{proof}

\begin{lem}\label{lem:unramified}
For a prime $p\equiv3\pmod4$, the set $C_{1,1}(\Q_p)$ is empty if and only if
$p\in\mathcal{E}=\{3,11,19,31\}$.
\end{lem}

\begin{proof}
For large primes we use the Weierstrass model of $E$ from \cite{BM},
\[
 Y^2=X^3+109X^2+224X,\qquad
 \Delta=2^{14}\cdot5\cdot7^2\cdot13^3.
\]
The linear transformation
\[
 (a:b:c)=(56-X+Y:56-X-Y:-56-12X)
\]
has determinant $-1456=-2^4\cdot7\cdot13$. For every prime $p>397$ this
transformation is invertible over $\F_p$, the cubic $E$ has good reduction, and
the axis intersections in \eqref{eq:axis} remain transverse. Consequently
$C_{1,1}$ has smooth reduction of genus $10$ modulo $p$. The Hasse--Weil bound
gives $p+1-20\sqrt{p}>0$ for all $p>397$, and Hensel's lemma lifts a smooth
$\F_p$-point to $C_{1,1}(\Q_p)$.

For $p\le397$ a finite computation suffices. By symmetry, normalise a nonzero
coordinate to $1$ and set $H(x,y)=F(x^2,y^2,1)$. Enumerating
$0\le x\le y\le(p-1)/2$ for each prime $p\le397$ with $p\equiv3\pmod4$ reveals
no zero precisely for $p\in\{3,11,19,31\}$, whereas every other such prime
admits a zero with $(H_x,H_y)\ne(0,0)$, which lifts to $\Q_p$ by Hensel's
lemma. The accompanying supplement records an explicit lifting witness for each
soluble prime, including the bad-reduction prime $p=7$.
\end{proof}

\begin{proof}[Proof of Theorem~\ref{thm:local}]
Over $\R$, the positive point $(a,b,c)=(h,1,1)$ with $h=(7+\sqrt{65})/2$
satisfies $F(h,1,1)=0$ and therefore lifts to $C_{k,d}(\R)$ for all positive
$k,d$.

Now let $p$ be an odd prime. When $p\nmid kd$, all three weights $1,k,d$ are
$p$-adic units. If $p\equiv1\pmod4$, two of their square classes must coincide,
allowing two weighted squares to cancel on a coordinate axis via
\eqref{eq:axis}. If $p\equiv3\pmod4$, any two distinct square classes have
ratio $-1$ in $\Q_p^\times/\Q_p^{\times2}$ and again cancel on an axis. The
sole remaining case has all three weights in the same square class, in which
case $C_{k,d}\simeq C_{1,1}$ over $\Q_p$ and Lemma~\ref{lem:unramified}
applies. When exactly one of $k,d$ is divisible by $p$,
Lemma~\ref{lem:ramified} gives the second and third rows directly. When
$p\mid k$ and $p\mid d$, reduction modulo $p$ in primitive coordinates first
forces $p\mid x$; writing $x=pX$ and dividing all three weighted coordinates by
$p$ transforms the weights into $(p,k/p,d/p)$, so Lemma~\ref{lem:ramified}
again yields the fourth row.

At $p=2$, three odd weights either contain two classes whose ratio is
$7\pmod8$, which cancel on a coordinate axis by \eqref{eq:axis}, or else have a
repeated square class. In the latter case, scaling and permuting coordinates
reduces to $C_{1,u}$ with $u\in\{1,3,5,7\}$. When exactly one weight is even,
we normalise its square class to $k\in\{2,6,10,14\}$ and the remaining odd
weight to $d\in\{1,3,5,7\}$. For $d=7$, the axis point $(\sqrt{-7}:0:1)$ lies
in $C_{k,7}(\Q_2)$ by \eqref{eq:axis}. The remaining soluble cases are
established by the explicit integral witnesses in Table~\ref{tab:two}, where
$f=F(x^2,ky^2,dz^2)$ and $e=\min_i v_2(\partial_i f)$; the inequality
$v_2(f)>2e$ permits Hensel lifting with two coordinates held fixed. For
$d\in\{1,5\}$, testing all square residues $0,1,4,9\pmod{16}$ with at least one
odd coordinate produces no solution modulo $16$ for any of the four even
classes $k\in\{2,6,10,14\}$. Interchanging $k$ and $d$ settles the symmetric
case with $k$ odd and $d$ even. Finally, for odd $u,v$, the rational change of
coordinates
\[
 (x:y:z)\longmapsto(uy:x/2:z)
 \quad\text{identifies}\quad C_{2u,2v}\simeq C_{2u,uv},
\]
because the transformed polynomial equals $(u/2)^3$ times the original
polynomial. Removing odd square factors from $uv$ preserves its residue class
modulo $4$, which proves the final $2$-adic condition.
\end{proof}

\begin{table}[htbp]
\centering\small
\caption{Integral $2$-adic Hensel lifting witnesses for Theorem~\ref{thm:local}.}\label{tab:two}
\begin{tabular}{@{}cccc@{}}
\toprule
$(k,d)$&$(x,y,z)$&$v_2(f)$&$e$\\\midrule
$(1,1)$&$(1,2,3)$&5&2\\
$(1,3)$&$(1,1,1)$&6&2\\
$(1,5)$&$(1,1,2)$&8&2\\
$(1,7)$&$(1,1,1)$&5&2\\
$(2,3)$&$(1,2,3)$&5&2\\
$(6,3)$&$(1,2,1)$&6&2\\
$(10,3)$&$(1,2,3)$&6&2\\
$(14,3)$&$(1,2,1)$&5&2\\\bottomrule
\end{tabular}
\end{table}

\begin{cor}\label{cor:effective}
Write a positive squarefree parameter as $d=2^\delta n$, with $n$ odd and
$\delta\in\{0,1\}$. The curve $C_{2,d}$ violates the Hasse principle if and
only if no prime factor of $n$ is congruent to $5$ or $7\pmod{24}$, and
\[
 n\equiv3\pmod4,\qquad \chi_{31}(n)=-1.
\]
The smallest such parameter is $d=3$.
\end{cor}

\begin{proof}
Theorem~\ref{thm:global} shows that $C_{2,d}(\Q)=\varnothing$ for every
positive $d$. For odd $d=n$, Theorem~\ref{thm:local} together with
\eqref{eq:B-simple} yields precisely the displayed conditions (noting that
$\chi_q(2)=-1$ for $q\in\{3,11,19\}$ while $\chi_{31}(2)=1$). For even $d=2n$,
the coordinate change in the proof of Theorem~\ref{thm:local} gives
$C_{2,2n}\simeq C_{2,n}$. The conditions are satisfied for $n=3$ and fail for
$n=1$.
\end{proof}

\section{Counting all middle weights}
\begin{figure}[htbp]
\centering
\includegraphics[width=0.84\textwidth]{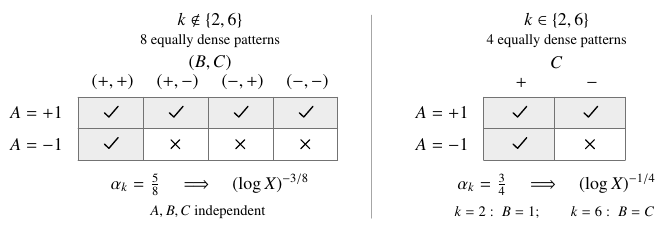}
\caption{Allowed prime factors for squarefree $k$ and $p\nmid6k$.
Here $A=(-k/p)$, $B=(2k/p)$ and $C=(3/p)$; ticks mark
$A=1$ or $B=C=1$. Patterns within each panel have equal prime density.}
\label{fig:characters}
\end{figure}

Throughout this section $k$ is a positive squarefree integer; replacing a
general positive integer $k$ by its squarefree part alters neither the
isomorphism classes of the curves $C_{k,d}$ nor the counts. We begin by
separating the conditions on the prime factors of $d$ from the finitely many
character conditions on $d$ itself. Define the set of allowed primes
\[
 \mathcal{P}_k=\{p>3:p\nmid k,\ B_p(k)\}
       \ \cup\ \begin{cases}\{3\},&3\nmid k,\ \chi_3(k)=-1,\\
                              \varnothing,&\text{otherwise},
                 \end{cases}
\]
and let $h_k$ be the indicator function of squarefree positive integers
supported on $\mathcal{P}_k$. The negative square class $[-k]$ is independent of
the positive classes $[2k]$ and $[3]$, whereas $[2k]$ and $[3]$ are dependent
precisely when $k\in\{2,6\}$. Generically, the second alternative in
\eqref{eq:B} imposes two independent sign conditions, whereas for
$k\in\{2,6\}$ it imposes only one. Hence $\mathcal{P}_k$ has Dirichlet density
$1/2+(1/2)(1/4)=5/8$ when $k\notin\{2,6\}$, and $1/2+(1/2)(1/2)=3/4$ when
$k\in\{2,6\}$. This accounts for the exponent dichotomy in
Theorem~\ref{thm:universal}; Figure~\ref{fig:characters} illustrates all
possible sign patterns.

Write $\chi_{-4}(n)=(-1)^{(n-1)/2}$ for odd $n$, extended by zero to even $n$,
and introduce the set of independent quadratic Dirichlet characters
\begin{equation}\label{eq:characters}
\begin{split}
 \mathcal{X}_k={}&\{\chi_{-4}:2\mid k\}\\
 &\cup\{\chi_p:p\mid k,\ p\text{ odd},\ p\not\equiv13,23\pmod{24}\}\\
 &\cup\{\chi_q:q\in\mathcal{E},\ q\nmid k,\ \chi_q(k)=1\},
 \qquad r_k=|\mathcal{X}_k|.
\end{split}
\end{equation}
Here the first set is empty when $k$ is odd. Distinct odd conductors together
with the possible conductor $4$ ensure that the characters in $\mathcal{X}_k$
are multiplicatively independent. Moreover, every character in $\mathcal{X}_k$
is non-vanishing on the support of $h_k$: primes dividing $2k$ are excluded
from $\mathcal{P}_k$, and if $q\in\mathcal{E}$ satisfies $\chi_q(k)=1$, then
$B_q(k)$ fails by \eqref{eq:B-simple}.

Put $k_o=k/\gcd(k,2)$. For an odd positive squarefree integer $d$, write
$t=\gcd(d,k_o)$ and $d=tn$. By Theorem~\ref{thm:local} and \eqref{eq:B-simple},
everywhere local solubility of $C_{k,d}$ is equivalent to $h_k(n)=1$ together
with
\begin{equation}\label{eq:targets}
 \chi(n)=\varepsilon_\chi(t)\quad(\chi\in\mathcal{X}_k),\qquad
 \varepsilon_\chi(t)=
 \begin{cases}
 \chi_p\bigl(-(t/p)(k/p)\bigr),&\chi=\chi_p,\ p\mid t,\\
 \chi(-t),&\text{otherwise}.
 \end{cases}
\end{equation}
In particular, when $t=1$, all target signs satisfy $\varepsilon_\chi(1)=\chi(-1)$.

\begin{lem}\label{lem:mean-gap}
For every non-trivial product $\theta$ of characters in $\mathcal{X}_k$ from
\eqref{eq:characters}, the prime mean of $h_k\theta$ is strictly smaller than
$\alpha_k$. Moreover, every prime satisfying
\begin{equation}\label{eq:nonempty}
 d\equiv-1\pmod{24\cdot11\cdot19\cdot31\cdot k}
\end{equation}
defines an everywhere locally soluble curve $C_{k,d}$.
\end{lem}

\begin{proof}
Choose a common modulus $M$ divisible by the conductors of all characters in
$\mathcal{X}_k$ as well as the quadratic characters $A(p)=(-k/p)$,
$B(p)=(2k/p)$ and $C(p)=(3/p)$. Inside $(\Z/M\Z)^\times$, the allowed
unramified residue classes form the set
\[
 U=\ker A\ \cup\ (\ker B\cap\ker C).
\]
Because $A$ is odd while $B$ and $C$ are even, we have $-1\in U$ but
$-1\notin\ker A$. Since $\ker A$ has index $2$ in $(\Z/M\Z)^\times$, it follows
that $U$ generates the entire unit group $(\Z/M\Z)^\times$. If the prime mean
of $h_k\theta$ were equal to $\alpha_k$, then $\theta$ would take the value $1$
throughout $U$ and hence on all of $(\Z/M\Z)^\times$, contradicting the
non-triviality of $\theta$. Finally, the modulus in \eqref{eq:nonempty} is a
multiple of all conductors above; its residue class $-1$ lies in $U$ and
satisfies every target sign in \eqref{eq:targets} for $t=1$.
\end{proof}

\begin{proof}[Proof of the squarefree counts in Theorem~\ref{thm:universal}]
Let $L_k(X)$ count the odd positive squarefree integers $d\le X$ for which
$C_{k,d}$ is everywhere locally soluble. By \eqref{eq:targets}, the
contribution from a fixed divisor $t\mid k_o$ is the sum over $n\le X/t$ of
\[
 2^{-r_k}h_k(n)\prod_{\chi\in\mathcal{X}_k}
                  \bigl(1+\varepsilon_\chi(t)\chi(n)\bigr).
\]
Expanding the product, each unscaled summand $h_k\theta$ is multiplicative,
satisfies $|h_k(n)\theta(n)|\le1$, and is periodic on primes outside finitely
many bad primes. The prime number theorem in arithmetic progressions together
with the Landau--Selberg--Delange theorem \cite[Theorem~1]{LSD} therefore
applies. If $\beta$ denotes the prime mean of a non-principal term $h_k\theta$,
its partial sum is $O_k(X(\log X)^{\beta-1})$, which is of strictly lower order
by Lemma~\ref{lem:mean-gap}. The principal term yields
$L_k(X)\sim c_kX(\log X)^{\alpha_k-1}$, where
\begin{equation}\label{eq:constant}
 c_k=\frac{2^{-r_k}}{\Gamma(\alpha_k)}
       \prod_{p\mid k_o}\left(1+\frac{1}{p}\right)
       \prod_p\left(1+\frac{\mathbf{1}_{\mathcal{P}_k}(p)}{p}\right)
                \left(1-\frac{1}{p}\right)^{\alpha_k}>0,
\end{equation}
with the second product taken in increasing prime order. Its convergence to a
positive limit follows from the prime number theorem in fixed residue classes,
and the first product equals $\sum_{t\mid k_o}1/t$. Combining this asymptotic
with \eqref{eq:twist-class} and Faltings' theorem \cite{faltings} yields
$N_k(X)=L_k(X)+O_k(1)$, with no effective bound on the $O_k(1)$ error term.

For even squarefree parameters, write $d=2tn$ with $t\mid k_o$ and $n$ odd. By
Theorem~\ref{thm:local}, if $k\equiv1\pmod4$ then the $2$-adic condition
excludes all even $d$. Otherwise, the same character set \eqref{eq:characters}
arises with modified target signs in \eqref{eq:targets}: every odd-conductor
target is multiplied by $\chi_p(2)$, and when $k$ is even the $\chi_{-4}$
target becomes $-\chi_{-4}((k/2)t)$. Neither the support $\mathcal{P}_k$ nor the
strict mean gap of Lemma~\ref{lem:mean-gap} changes. Since $n$ now ranges up to
$X/(2t)$, the even branch contributes $c_k/2$ to the leading constant,
establishing the final assertion of Theorem~\ref{thm:universal}.
\end{proof}

To express the exact prime density, identify quadratic Dirichlet characters
with rational square classes via their values $(v/p)$ at unramified primes:
specifically, $\chi_p$ corresponds to $p^*=(-1)^{(p-1)/2}p$ and $\chi_{-4}$
corresponds to $-1$. Let $V_k$ be the $\F_2$-subspace of $\Q^\times/\Q^{\times2}$
spanned by the classes corresponding to \eqref{eq:characters}, and set
\[
 W_k=V_k+\langle[2k],[3]\rangle,\qquad
 r=\dim_{\F_2} V_k=r_k,\qquad s=\dim_{\F_2} W_k-r.
\]

\begin{thm}\label{thm:prime-density}
The relative natural density of prime parameters $d$ for which $C_{k,d}$
violates the Hasse principle is
\begin{equation}\label{eq:rho}
 \rho_k=2^{-r}
 \begin{cases}
 2^{-s},&[-k]\in V_k,\\
 \tfrac{1}{2}+2^{-s},&[-k]\in W_k\setminus V_k,\\
 \tfrac{1}{2}+2^{-s-1},&[-k]\notin W_k.
 \end{cases}
\end{equation}
In particular, $\rho_k>0$ for every positive integer $k$.
\end{thm}

\begin{proof}
Outside finitely many primes, the character conditions in \eqref{eq:targets}
for a prime parameter $d$ (so $t=1$) read $\chi(d)=\chi(-1)$ for all
$\chi\in\mathcal{X}_k$. In a common unit group $(\Z/M\Z)^\times$ as in the proof
of Lemma~\ref{lem:mean-gap}, these conditions cut out the coset $(-1)H$ of
proportion $2^{-r}$, where $H$ is the annihilator of $V_k$. Writing an element
of this coset as $-h$ with $h\in H$, the allowed-prime condition
$d\in\mathcal{P}_k$ becomes
\[
 A(h)=-1\quad\text{or}\quad B(h)=C(h)=1.
\]
Within $H$, the second event has proportion $2^{-s}$. If $[-k]\in V_k$, then
$A(h)=1$ on all of $H$ and the first event is empty. If
$[-k]\in W_k\setminus V_k$, then $A$ is a non-trivial product of $B$ and $C$ on
$H$, so the first event has proportion $1/2$ and is disjoint from the second.
Otherwise $[-k]\notin W_k$, so the first event has proportion $1/2$ and is
independent of the second. By equidistribution of quadratic characters in
arithmetic progressions (Dirichlet's theorem), this establishes \eqref{eq:rho}.
By Theorem~\ref{thm:universal}, the finitely many globally soluble prime
parameters do not affect the density.
\end{proof}

For illustration, \eqref{eq:rho} gives
\[
\begin{array}{c|ccccc}
 k&1&2&3&6&7\\\hline
 \rho_k&3/64&3/16&1/16&1/8&1/64.
\end{array}
\]
These densities are exact even when the finite global exception set is not
effectively determined; in weight two, Corollary~\ref{cor:effective} renders
the classification completely effective.

\section*{Computational supplement}
The supplementary archive accompanying this manuscript provides exact
standard-library Python verification scripts for the $2$-isogeny descent
congruences of Lemma~\ref{lem:rank-zero}, all small-prime lifting witnesses in
Lemma~\ref{lem:unramified} and Table~\ref{tab:two}, the local character
formulation \eqref{eq:targets}, and the prime-density formula \eqref{eq:rho},
together with an accompanying note on additional effective weights and finite
square-class sieves.

\section*{Acknowledgements}
The authors independently conceived the mathematical framework, proof
strategies, and theoretical results of this work. Standard automated tools were
used only in a minor auxiliary capacity for routine computational checks and
light editorial polishing; all proofs, verifications, and conclusions remain
solely the responsibility of the authors.

\bibliographystyle{amsplain}
\bibliography{references}

\end{document}